\documentclass[11pt,reqno]{amsart}
\usepackage{amsmath,amssymb,amsthm,hyperref}
\usepackage[margin=1.1in]{geometry}
\newtheorem{theorem}{Theorem}[section]
\newtheorem{lemma}[theorem]{Lemma}
\newtheorem{corollary}[theorem]{Corollary}
\numberwithin{equation}{section}
\usepackage{orcidlink}
\allowdisplaybreaks
\begin{document}
\title[Sums of powers of parts]{$q$-series proofs of congruences for sums of powers of parts in partitions}
\author{D. S. Gireesh \orcidlink{0000-0002-2804-6479}}
\address{Department of Mathematics, B.M.S. College of Engineering, P.O. Box No.: 1908, Bull Temple Road, Bengaluru-560 019, Karnataka, India.}
\email{gireeshdap@gmail.com}
\begin{abstract}
Let $S_r(n)$ denote the sum of the $r$th powers of all parts in all partitions of $n$. These numbers coincide with the frequency moments recently studied by Bal by means of half-integral weight modular forms. In this paper, we give $q$-series proofs of the congruences $S_3(7n)\equiv S_3(7n+5)\equiv0\pmod7$, $S_3(11n+6)\equiv0\pmod{11}$ and $S_7(11n+6)\equiv0\pmod{11}$, and deduce further congruences for $S_r(n)$ with $r$ in suitable residue classes.
\end{abstract}
\maketitle

\section{Introduction}
A partition of a positive integer $n$ is a non-increasing sequence of positive integers whose sum equals $n$. Let $p(n)$ denote the number of partitions of $n$, with the generating function given by
\[\sum_{n\ge0}p(n)q^n=\frac{1}{f_1}.\]
Throughout this paper, we define
\[f_r:=(q^r;q^r)_\infty=\prod_{m=1}^{\infty}(1-q^{rm}),\qquad |q|<1.\]
One of the most celebrated discoveries in the theory of partitions is the set of congruences of Ramanujan \cite{Ram19,Ram21},
\begin{equation}\label{ram}
p(5n+4)\equiv0\pmod5,\quad p(7n+5)\equiv0\pmod7,\quad p(11n+6)\equiv0\pmod{11}.
\end{equation}
These congruences led Dyson \cite{Dys44} to seek a statistic on partitions that explains them combinatorially. He proposed the rank, and conjectured the existence of another statistic, the crank, which was later found by Andrews and Garvan \cite{AG88}. This showed that much of the arithmetic of $p(n)$ is carried by statistics on the parts of partitions. A natural way to study a statistic is through its moments. Atkin and Garvan \cite{AtG03} obtained relations between the moments of ranks and cranks by means of differential equations, and Andrews \cite{And08} showed that the number of smallest parts in the partitions of $n$ is connected with the second rank moment and satisfies congruences modulo $5$, $7$ and $13$.

The most basic statistic of all is the size of a part. For an integer $r\ge0$, let $S_r(n)$ denote the sum of the $r$th powers of all the parts in all the partitions of $n$, that is,
\[S_r(n)=\sum_{\lambda\vdash n}\ \sum_{i=1}^{\ell(\lambda)}\lambda_i^{\,r},\qquad S_r(0)=0.\]
Thus $S_0(n)$ counts the total number of parts, while
\[S_1(n)=np(n).\]
Hence the congruences \eqref{ram} also hold for $S_1(n)$, and it is natural to ask whether higher powers of the parts behave in a similar way. The first few values of $S_2(n)$, beginning with $S_2(1)$, are
\[1,\;6,\;17,\;44,\;87,\;180,\;311\]
\cite{OEIS}. For example, the partitions $4$, $3+1$, $2+2$, $2+1+1$ and $1+1+1+1$ give
\[S_2(4)=16+10+8+6+4=44.\]

We first record the generating function of $S_r(n)$, since it is the starting point of everything that follows. Let $w_r(\lambda)=\sum_i\lambda_i^{\,r}$ and $|\lambda|=\sum_i\lambda_i$. Consider
\[F(z,q):=\prod_{m\ge1}\frac{1}{1-z^{m^r}q^m}=\sum_{\lambda}z^{w_r(\lambda)}q^{|\lambda|}.\]
Differentiating with respect to $z$ at $z=1$, and using logarithmic differentiation on the product, we obtain
\begin{equation}\label{gf}
\sum_{n\ge0}S_r(n)q^n=\frac{1}{f_1}\sum_{m\ge1}\frac{m^rq^m}{1-q^m}.
\end{equation}
Writing
\[\sigma_r(k)=\sum_{d\mid k}d^r,\]
we have
\[\sum_{m\ge1}\frac{m^rq^m}{1-q^m}=\sum_{k\ge1}\sigma_r(k)q^k,\]
and therefore, for $n\ge1$,
\begin{equation}\label{conv}
S_r(n)=\sum_{k=1}^{n}\sigma_r(k)\,p(n-k).
\end{equation}
Thus $S_r(n)$ links the additive theory of partitions with the multiplicative theory of divisors. Multiplying \eqref{gf} by $f_1$ and using Euler's pentagonal number theorem
\begin{equation}\label{euler}
f_1=\sum_{j=-\infty}^{\infty}(-1)^jq^{j(3j-1)/2},
\end{equation}
we obtain, for $n\ge1$, the recurrence
\begin{equation}\label{rec}
S_r(n)+\sum_{j\ne0}(-1)^jS_r\!\left(n-\frac{j(3j-1)}{2}\right)=\sigma_r(n),
\end{equation}
where $S_r(m)=0$ for $m\le0$. For example, for $r=2$ and $n=4$, the terms $j=1$ and $j=-1$ give
\[S_2(4)-S_2(3)-S_2(2)=\sigma_2(4)=21,\]
and so $S_2(4)=21+17+6=44$.

The numbers $S_r(n)$ have another interpretation. Let $F_k(n)$ be the total number of occurrences of the part $k$ in all partitions of $n$, and recall the conventions $p(0)=1$ and $p(m)=0$ for $m<0$. A partition of $n$ contains at least $j$ copies of $k$ exactly when removing $j$ copies of $k$ leaves a partition of $n-jk$, and so
\[F_k(n)=\sum_{j\ge1}p(n-jk).\]
Since a partition with exactly $c$ copies of $k$ is counted $c$ times, interchanging the order of summation gives
\begin{equation}\label{freq}
S_r(n)=\sum_{k\ge1}k^r\,F_k(n).
\end{equation}
The right-hand side of \eqref{freq} is the $r$th frequency moment $M_r(n)$ studied by Bal and Bhatnagar \cite{BB22} and by Bal \cite{Bal26}. In their language one records how often each part size occurs and weights the occurrences by $k^r$; in ours, one adds the $r$th powers of the parts of each partition and sums over all partitions of $n$. The two points of view define the same sequence, and \eqref{conv} is exactly the divisor convolution that their master identity produces. Moments of parts also arise from hook lengths \cite{BM01}.

The generating function \eqref{gf} also explains why modular forms enter. For odd $r\ge3$, the series $\sum_k\sigma_r(k)q^k$ is, after adding a constant and rescaling, the Eisenstein series of weight $r+1$ on $\mathrm{SL}_2(\mathbb{Z})$, whereas for $r=1$ it is quasimodular, being a multiple of $1-E_2$. For $r=1$, \eqref{gf} gives $S_1(n)=np(n)$, so that \eqref{ram} yields congruences at once. The next odd case is $r=3$, where
\[1+240\sum_{k\ge1}\sigma_3(k)q^k=E_4\]
is a modular form of weight $4$ on $\mathrm{SL}_2(\mathbb{Z})$. Bal \cite{Bal26} observed that, after multiplying by a suitably normalized $\eta^{-1}$, that is, after dividing by $f_1$, one obtains a modular form of half-integral weight on a congruence subgroup. He projected the series to arithmetic progressions and checked the vanishing of coefficients modulo a prime $\ell$ by computer up to the half-integral Sturm bound. This led to the congruences
\[S_3(7n+5)\equiv0\pmod7,\qquad S_3(11n+6)\equiv0\pmod{11},\qquad S_7(11n+6)\equiv0\pmod{11},\]
together with $S_3(7n)\equiv0\pmod7$ and $S_3(11n)\equiv0\pmod{11}$ \cite[Theorem 5.1(iv)]{Bal26}. Such a certification establishes that a congruence is true, but it relies on a substantial amount of the theory of modular forms of half-integral weight and on machine computation, and it does not show why the coefficients vanish.

The purpose of this paper is to give proofs of these congruences by $q$-series methods, using only classical identities. Our tools are the differential operator
\[\vartheta=q\frac{d}{dq},\]
Ramanujan's differential equation for the Eisenstein series, Jacobi's identity, and the Macdonald identity for the root system $B_2$ (which is equivalent to Winquist's identity \cite{Win69}). The vanishing of the coefficients then becomes visible: modulo $7$ it comes from the residues of triangular numbers, and modulo $11$ from the fact that $-1$ is not a square modulo $11$. The main results are as follows. We prove the congruences for $7n$, $7n+5$ and $11n+6$; the congruence $S_3(11n)\equiv0\pmod{11}$ is not treated here.

\begin{theorem}\label{main1}
For each $n\ge0$, we have
\begin{align}
S_3(7n)&\equiv0\pmod7,\label{c70}\\
S_3(7n+5)&\equiv0\pmod7,\label{c7}\\
S_3(11n+6)&\equiv0\pmod{11},\label{c11}\\
S_7(11n+6)&\equiv0\pmod{11}.\label{c711}
\end{align}
\end{theorem}

The congruences \eqref{c70}--\eqref{c711} extend to further values of $r$ by Fermat's little theorem. All of the families in the following corollary already appear in Bal \cite[Theorem 5.1(i),(iii),(iv)]{Bal26}, where they are obtained by the same reduction; we include them with proofs for completeness.

\begin{corollary}\label{lift}
For all integers $n,t\ge0$, we have
\begin{align}
S_{6t+3}(7n)&\equiv0\pmod7,\label{c121}\\
S_{6t+3}(7n+5)&\equiv0\pmod7,\label{c122}\\
S_{10t+3}(11n+6)&\equiv0\pmod{11},\label{c123}\\
S_{10t+7}(11n+6)&\equiv0\pmod{11}.\label{c124}
\end{align}
Moreover, for all integers $n,t\ge0$, we have
\begin{align}
S_{4t+1}(5n+4)&\equiv0\pmod5,\\
S_{6t+1}(7n+5)&\equiv0\pmod7,\\
S_{10t+1}(11n+6)&\equiv0\pmod{11}.
\end{align}
\end{corollary}

We also record the elementary congruences that follow directly from \eqref{gf}.

\begin{theorem}\label{main2}
For each $n\ge0$, we have
\begin{align}
S_2(n)&\equiv np(n)\pmod2,\label{m2}\\
S_3(n)&\equiv np(n)\pmod6,\label{m6}\\
S_5(n)&\equiv np(n)\pmod{30}.\label{m30}
\end{align}
In particular,
\begin{align}
S_2(2n)&\equiv0\pmod2,\label{z2}\\
S_5(5n)&\equiv0\pmod5,\label{z50}\\
S_5(5n+4)&\equiv0\pmod5.\label{z54}
\end{align}
\end{theorem}

The paper is organized as follows. In Section 2, we collect the preliminary identities, including representations of $f_1^{10}$, $E_4f_1^{10}$ and $E_8f_1^{10}$ as theta series, which we derive from the Macdonald identity. Section 3 contains the proofs of the results above.

\section{Preliminaries}
In this section, we collect the notation and the classical identities that are used in the proofs.

Let
\[J:=f_1^3,\]
\[L:=\sum_{k\ge1}\sigma_1(k)q^k,\]
\[M:=\sum_{k\ge1}\sigma_3(k)q^k,\]
\[N:=\sum_{k\ge1}\sigma_7(k)q^k,\]
\[E_4:=1+240M,\]
\[E_8:=1+480N.\]
The following identity is classical. It is equivalent to the convolution formula
\[120\sum_{k=1}^{n-1}\sigma_3(k)\sigma_3(n-k)=\sigma_7(n)-\sigma_3(n),\]
see \cite{Ram16}, and it also follows from the fact that the space of modular forms of weight $8$ on $\mathrm{SL}_2(\mathbb{Z})$ is one-dimensional. We have
\begin{equation}\label{e8}
E_8=E_4^2.
\end{equation}
Ramanujan's differential equation \cite{Ram16} can be written as
\begin{equation}\label{rde}
5M=6\vartheta L-L+12L^2.
\end{equation}
Jacobi's identity \cite{And98} states that
\begin{equation}\label{jacobi}
J=\sum_{k\ge0}(-1)^k(2k+1)q^{k(k+1)/2}.
\end{equation}
We also have
\begin{equation}\label{df}
\vartheta f_1=-Lf_1.
\end{equation}

\begin{lemma}\label{b2}
Let
\[\Lambda=\{(6a+3,\,6b+1): a,b\in\mathbb{Z},\ a+b\ \text{even}\},\]
and
\[\mathcal{N}(x,y)=\frac{x^2+y^2-10}{24}.\]
Then
\begin{align}
f_1^{10}&=\frac{1}{96}\sum_{(x,y)\in\Lambda}\mathrm{Im}\big((x+iy)^4\big)q^{\mathcal{N}(x,y)},\label{w10}\\
E_4\,f_1^{10}&=\frac{1}{5376}\sum_{(x,y)\in\Lambda}\mathrm{Im}\big((x+iy)^8\big)q^{\mathcal{N}(x,y)},\label{e10}\\
E_8\,f_1^{10}&=-\frac{1}{658944}\sum_{(x,y)\in\Lambda}\mathrm{Im}\big((x+iy)^{12}\big)q^{\mathcal{N}(x,y)}.\label{e810}
\end{align}
\end{lemma}
\begin{proof}
Let
\[z=(u,v).\]
The positive roots of $B_2$ take the values
\[\alpha(z)\in\{u,\;v,\;u+v,\;u-v\},\]
the Weyl group $W$ is the group of symmetries of the square, and
\[\rho=\left(\tfrac32,\tfrac12\right).\]
The Macdonald identity \cite{Mac72} (see also \cite{Win69}) reads
\begin{equation}\label{mac}
f_1^2\prod_{\alpha>0}\Big(2\sinh\tfrac{\alpha}{2}\prod_{n\ge1}(1-q^ne^{\alpha})(1-q^ne^{-\alpha})\Big)=\sum_{\lambda}q^{(|\lambda|^2-|\rho|^2)/6}\sum_{w\in W}\det(w)e^{w\lambda\cdot z},
\end{equation}
where $\lambda$ runs over $(x/2,y/2)$ with $(x,y)\in\Lambda$. We expand the left side in powers of the roots. We have
\[\log\frac{\sinh(\alpha/2)}{\alpha/2}=\sum_{k\ge1}c_k\alpha^{2k},\]
where
\[c_1=\frac1{24},\]
\[c_2=-\frac1{2880},\]
\[c_3=\frac1{181440},\]
\[c_4=-\frac1{9676800},\]
and
\[\log\prod_{n\ge1}\frac{(1-q^ne^{\alpha})(1-q^ne^{-\alpha})}{(1-q^n)^2}=-2\sum_{k\ge1}\frac{\alpha^{2k}}{(2k)!}\sum_{m\ge1}\sigma_{2k-1}(m)q^m.\]
Combining the two series, the left side of \eqref{mac} equals
\[f_1^{10}\,uv(u^2-v^2)\exp(\Phi),\]
where
\[\Phi=\frac{E_2}{24}S_2-\frac{E_4}{2880}S_4+\frac{E_6}{181440}S_6-\frac{E_8}{9676800}S_8+\cdots,\]
\[S_k:=\sum_{\alpha>0}\alpha^k,\]
and $E_2=1-24L$, $E_6=1-504\sum_{m}\sigma_5(m)q^m$.

Now put
\[u=s\cos\theta,\]
\[v=s\sin\theta.\]
Then
\[uv(u^2-v^2)=\frac{s^4}{4}\sin4\theta,\]
\[S_2=3s^2,\]
\[S_4=s^4\Big(\frac{15}{4}-\frac34\cos4\theta\Big).\]
Since $S_k$ is invariant under the symmetries of the square, only the harmonics $\cos4j\theta$ occur in it; $S_6$ contains only $1$ and $\cos4\theta$, while a direct computation gives
\[S_8=s^8\Big(\frac{595}{64}-\frac{105}{16}\cos4\theta+\frac{17}{64}\cos8\theta\Big).\]
We compare the coefficients of $s^{4j}\sin4j\theta$ for $j=1,2,3$ on the two sides of \eqref{mac}.

\emph{Degree $4$.} The coefficient of $s^4\sin4\theta$ on the left is $f_1^{10}/4$.

\emph{Degree $8$.} The part of $\exp(\Phi)$ of degree $4$ in $s$ is $-\frac{E_4}{2880}S_4+\frac12\big(\frac{E_2}{24}S_2\big)^2$, and the second term is independent of $\theta$. Since
\[\sin4\theta\cos4\theta=\tfrac12\sin8\theta,\]
the coefficient of $s^8\sin8\theta$ on the left is
\[\frac14\cdot\frac{E_4}{2880}\cdot\frac34\cdot\frac12\,f_1^{10}=\frac{E_4f_1^{10}}{30720}.\]

\emph{Degree $12$.} We need the part of $\exp(\Phi)$ of degree $8$ in $s$ that contains $\cos8\theta$. The products of the terms of $\Phi$ of total degree $8$ are
\[S_8,\quad S_2S_6,\quad S_4^2,\quad S_2^2S_4,\quad S_2^4,\]
and, because only $1$ and $\cos4\theta$ occur in $S_2$, $S_4$ and $S_6$, the harmonic $\cos8\theta$ appears only in $S_8$ and in $S_4^2$. Using
\[\cos^24\theta=\tfrac12(1+\cos8\theta),\]
the coefficient of $s^8\cos8\theta$ in $\exp(\Phi)$ is
\[-\frac{E_8}{9676800}\cdot\frac{17}{64}+\frac12\cdot\frac{E_4^2}{2880^2}\cdot\frac{9}{32}=-\frac{13\,E_8}{1238630400},\]
where we used \eqref{e8}. Since
\[\sin4\theta\cos8\theta=\tfrac12\big(\sin12\theta-\sin4\theta\big),\]
the coefficient of $s^{12}\sin12\theta$ on the left is
\[-\frac{13\,E_8f_1^{10}}{9909043200}.\]

On the right side of \eqref{mac}, let
\[\lambda=(\lambda_1,\lambda_2)=|\lambda|(\cos\phi,\sin\phi),\]
and let $\phi_w$ be the argument of $w\lambda$. For $k\in\{4,8,12\}$ we have
\[\sum_{w\in W}\det(w)\sin k\phi_w=8\sin k\phi,\]
and the coefficient of $\cos k(\theta-\phi)$ in $\cos^k(\theta-\phi)$ is $2^{1-k}$. Hence the coefficient of $s^k\sin k\theta$ in $\sum_w\det(w)e^{w\lambda\cdot z}$ is
\[\frac{2^{4-k}}{k!}\,\mathrm{Im}(\lambda_1+i\lambda_2)^k.\]
Putting
\[\lambda=\left(\tfrac x2,\tfrac y2\right),\]
the exponent $(|\lambda|^2-|\rho|^2)/6$ equals $\mathcal{N}(x,y)$, and
\[\mathrm{Im}(\lambda_1+i\lambda_2)^k=2^{-k}\,\mathrm{Im}\big((x+iy)^k\big).\]
Comparing the two sides for $k=4,8,12$ gives \eqref{w10}, \eqref{e10} and \eqref{e810}, respectively. For instance, for $k=12$,
\[E_8f_1^{10}=-\frac{9909043200}{13}\cdot\frac{1}{2^{20}\,12!}\sum_{(x,y)\in\Lambda}\mathrm{Im}\big((x+iy)^{12}\big)q^{\mathcal{N}(x,y)},\]
and the constant equals $-1/658944$.
\end{proof}

\emph{Remark.} Representations of $\eta^{10}$ times polynomials in Ramanujan's Eisenstein series as double series are due to Chan, Cooper and Toh \cite{CCT06,CCT07}, who also use the Macdonald and Winquist identities and treat the tenth power of $\eta$. The proof above is a direct and self-contained expansion of the $B_2$ Macdonald identity, and it gives \eqref{w10}, \eqref{e10} and \eqref{e810} at once. We include it because we need the three formulas in exactly this shape, with explicit constants, for the divisibility arguments in Section 3.

\begin{lemma}\label{diff}
We have
\begin{equation}\label{diffeq}
5M=\frac{18(\vartheta f_1)^2-6f_1\vartheta^2f_1+f_1\vartheta f_1}{f_1^2}.
\end{equation}
\end{lemma}
\begin{proof}
From \eqref{df}, we have
\[L=-\frac{\vartheta f_1}{f_1},\]
\[\vartheta L=\left(\frac{\vartheta f_1}{f_1}\right)^2-\frac{\vartheta^2f_1}{f_1}.\]
Substituting these in \eqref{rde}, we obtain \eqref{diffeq}.
\end{proof}

\section{Proofs of the results}
In this section, we prove Theorems \ref{main1} and \ref{main2} and Corollary \ref{lift}.

\begin{proof}[Proof of Theorem \ref{main2}]
Since
\[S_1(n)=np(n).\]
\eqref{gf} gives
\[\sum_{n\ge0}\big(S_r(n)-np(n)\big)q^n=\frac{1}{f_1}\sum_{m\ge1}\frac{(m^r-m)q^m}{1-q^m}.\]
For every integer $m$, we have
\[m^2\equiv m\pmod2,\]
\[m^3\equiv m\pmod6,\]
\[m^5\equiv m\pmod{30}.\]
This yields \eqref{m2}--\eqref{m30}. The congruences \eqref{z2} and \eqref{z50} follow from \eqref{m2} and \eqref{m30}, since $np(n)$ is divisible by $2$ when $n$ is even and by $5$ when $5\mid n$. Finally, \eqref{z54} follows from \eqref{m30} and the first congruence in \eqref{ram}.
\end{proof}

\begin{proof}[Proof of \eqref{c70} and \eqref{c7}]
Dividing \eqref{diffeq} by $f_1$ and using \eqref{gf} with $r=3$ and $r=1$, we obtain
\begin{equation}\label{five}
5\sum_{n\ge0}S_3(n)q^n=\frac{18(\vartheta f_1)^2-6f_1\vartheta^2f_1}{f_1^3}-\sum_{n\ge0}np(n)q^n.
\end{equation}
By the binomial theorem,
\[f_1^7\equiv f_7\pmod7.\]
We also have
\[\vartheta J=3f_1^2\,\vartheta f_1,\]
\[\vartheta^2J=6f_1(\vartheta f_1)^2+3f_1^2\,\vartheta^2f_1,\]
\[\vartheta^2(J^2)=2(\vartheta J)^2+2J\,\vartheta^2J.\]
Using these in \eqref{five}, we find that
\begin{equation}\label{key7}
5\sum_{n\ge0}S_3(n)q^n\equiv\frac{4}{f_7}\Big(J\,\vartheta^2J+\vartheta^2(J^2)\Big)-\sum_{n\ge0}np(n)q^n\pmod7.
\end{equation}
Setting $t_k=\frac{k(k+1)}{2}$ in \eqref{jacobi}, we have
\[(2k+1)^2=8t_k+1.\]
The squares modulo $7$ are $0,1,2,4$, and so $t_k\in\{0,1,3,6\}$ modulo $7$. If $t_k\equiv6\pmod7$, then $(2k+1)^2\equiv0\pmod7$, and so
\[2k+1\equiv0\pmod7.\]
The corresponding terms of \eqref{jacobi} therefore vanish modulo $7$, because of the factor $2k+1$. Thus, modulo $7$, $J$ is supported only on exponents in the residue classes $0,1,3$. The operator $\vartheta$ multiplies each coefficient by its exponent, and so this also holds for $\vartheta J$ and $\vartheta^2J$.

Taking the pairwise sumset modulo $7$ gives
\[\{0,1,3\}+\{0,1,3\}=\{0,1,2,3,4,6\}\pmod7.\]
This set does not contain $5$, and it contains $0$ only as $0+0$. Therefore, the coefficient of $q^{7n+5}$ is divisible by $7$ in both $J\,\vartheta^2J$ and $\vartheta^2(J^2)$. Similarly, an exponent divisible by $7$ in $J\,\vartheta^2J$ can only arise from a pair of exponents that are both divisible by $7$, and then the factor contributed by $\vartheta^2$ is divisible by $7$. In $\vartheta^2(J^2)$, the coefficient of $q^{7n}$ is multiplied by $(7n)^2$. Hence the coefficients of $q^{7n}$ in both series are divisible by $7$ as well.

It remains to consider the last term of \eqref{key7}. The coefficient of $q^{7n}$ in $\sum_{n\ge0}np(n)q^n$ is $7n\,p(7n)$, which is divisible by $7$. By the second congruence in \eqref{ram},
\[p(7n+5)\equiv0\pmod7,\]
and so the coefficient of $q^{7n+5}$ in this series is divisible by $7$ as well. Since $5$ is invertible modulo $7$ and $f_7$ is a series in $q^7$ with constant term $1$, \eqref{c70} and \eqref{c7} follow from \eqref{key7}.
\end{proof}

\begin{proof}[Proof of \eqref{c11}]
By the binomial theorem,
\[f_1^{11}\equiv f_{11}\pmod{11}.\]
We have
\[\vartheta^2(J^3)=72f_1^7(\vartheta f_1)^2+9f_1^8\,\vartheta^2f_1.\]
Therefore \eqref{five} becomes
\begin{equation}\label{key11}
5\sum_{n\ge0}S_3(n)q^n\equiv\frac{3}{f_{11}}f_1\,\vartheta^2(J^3)-\sum_{n\ge0}np(n)q^n\pmod{11}.
\end{equation}
By \eqref{df}, \eqref{rde} and \eqref{diffeq},
\[3f_1\,\vartheta^2(J^3)\equiv f_1^{10}(5M+L)\pmod{11},\]
\[\vartheta(f_1^{10})=-10f_1^{10}L\equiv f_1^{10}L\pmod{11},\]
\[240f_1^{10}M=E_4f_1^{10}-f_1^{10}.\]
Since $240$ is invertible modulo $11$, it is enough to show that the coefficients of $q^{11n+6}$ in $f_1^{10}$, $\vartheta(f_1^{10})$ and $E_4f_1^{10}$ are divisible by $11$. In \eqref{w10} and \eqref{e10}, the terms contributing to $q^{11n+6}$ satisfy
\[x^2+y^2=24(11n+6)+10,\]
and hence
\[x^2+y^2\equiv0\pmod{11}.\]
Since $-1$ is not a square modulo $11$, we have
\[x\equiv0\pmod{11},\]
\[y\equiv0\pmod{11}.\]
As $96$ and $5376$ are invertible modulo $11$, the coefficients of $q^{11n+6}$ in $f_1^{10}$ and $E_4f_1^{10}$ are divisible by $11$. The operator $\vartheta$ multiplies the coefficient of $q^{11n+6}$ by $11n+6$, which does not affect the divisibility. Finally,
\[p(11n+6)\equiv0\pmod{11},\]
and \eqref{c11} follows from \eqref{key11}. This completes the proof.
\end{proof}

\begin{proof}[Proof of \eqref{c711}]
By \eqref{gf} with $r=7$,
\[480\sum_{n\ge0}S_7(n)q^n=\frac{E_8-1}{f_1}.\]
Since $f_1^{11}\equiv f_{11}\pmod{11}$, we have
\[\frac{1}{f_1}\equiv\frac{f_1^{10}}{f_{11}}\pmod{11},\]
and so
\begin{equation}\label{key711}
480\sum_{n\ge0}S_7(n)q^n\equiv\frac{E_8f_1^{10}-f_1^{10}}{f_{11}}\pmod{11}.
\end{equation}
The number $480$ is invertible modulo $11$, and $f_{11}$ is a series in $q^{11}$. Hence it is enough to show that the coefficients of $q^{11n+6}$ in $E_8f_1^{10}$ and $f_1^{10}$ are divisible by $11$. For $f_1^{10}$ this was shown above. In \eqref{e810}, the terms contributing to $q^{11n+6}$ again satisfy
\[x^2+y^2\equiv0\pmod{11},\]
and hence
\[x\equiv y\equiv0\pmod{11}.\]
Therefore every $\mathrm{Im}\big((x+iy)^{12}\big)$ occurring is divisible by $11^{12}$. The constant $658944=2^9\cdot3^2\cdot11\cdot13$ contains one factor $11$, and so the coefficient of $q^{11n+6}$ in $E_8f_1^{10}$ is divisible by $11^{11}$. Now \eqref{c711} follows from \eqref{key711}.
\end{proof}

\begin{proof}[Proof of Corollary \ref{lift}]
Let $\ell$ be a prime and let $r,r'\ge1$ with
\[r\equiv r'\pmod{\ell-1}.\]
By Fermat's little theorem,
\[m^r\equiv m^{r'}\pmod\ell,\]
for every integer $m$ (both sides vanish when $\ell\mid m$). By \eqref{conv}, this gives
\[S_r(n)\equiv S_{r'}(n)\pmod\ell,\]
for all $n\ge0$. Taking $\ell=7$, $r=6t+3$, $r'=3$, and using \eqref{c70} and \eqref{c7}, we obtain \eqref{c121} and \eqref{c122}. Taking $\ell=11$, $r'=3$ with $r=10t+3$, and $r'=7$ with $r=10t+7$, and using \eqref{c11} and \eqref{c711}, we obtain \eqref{c123} and \eqref{c124}. For the remaining congruences, take $r'=1$ and $\ell=5,7,11$, so that
\[S_r(n)\equiv S_1(n)=np(n)\pmod\ell,\]
and use \eqref{ram}.
\end{proof}

\subsection*{Conflict of Interest} The author declares that there is no conflict of interest.
\subsection*{Funding} No funding was received for this article.
\subsection*{Data Availability} Data sharing is not applicable to this article as no data sets were generated or analyzed.

\end{document}